\pdfoutput=1
\PassOptionsToPackage{hyphens}{url}%
\documentclass[9pt,journal]{IEEEtran}%
\input{glyphtounicode}\pdfgentounicode=1%
\pdfglyphtounicode{parenleftbig}{0028}\pdfglyphtounicode{parenrightbig}{0029}\pdfglyphtounicode{parenleftbigg}{0028}\pdfglyphtounicode{parenrightbigg}{0029}%
\pdfglyphtounicode{slashbig}{002F}\pdfglyphtounicode{summationtext}{2211}\pdfglyphtounicode{summationdisplay}{2211}
\usepackage[T1]{fontenc}
\usepackage{amsmath,amssymb,lmodern,newtxtext,graphicx,booktabs,array,cite}
\usepackage[hidelinks]{hyperref}
\graphicspath{{fig/}}
\input{omllmm.fd}\input{omslmsy.fd}\input{ot1lmr.fd}
\DeclareFontShape{OML}{lmm}{m}{it}{<-7.5>lmmi10<7.5-8.5>lmmi8<8.5-9.5>lmmi9<9.5->lmmi10}{}
\DeclareFontShape{OML}{lmm}{b}{it}{<->lmmib10}{}
\DeclareFontShape{OML}{lmm}{bx}{it}{<->lmmib10}{}
\DeclareFontShape{OMS}{lmsy}{m}{n}{<-7.5>lmsy10<7.5-8.5>lmsy8<8.5-9.5>lmsy9<9.5->lmsy10}{}
\DeclareFontShape{OMS}{lmsy}{b}{n}{<->lmbsy10}{}
\DeclareFontShape{OT1}{lmr}{m}{n}{<-7.5>rm-lmr10<7.5-8.5>rm-lmr8<8.5-9.5>rm-lmr9<9.5->rm-lmr10}{}
\DeclareFontShape{OT1}{lmr}{bx}{n}{<-7.5>rm-lmbx10<7.5-8.5>rm-lmbx8<8.5-9.5>rm-lmbx9<9.5->rm-lmbx10}{}
\expandafter\def\expandafter\UrlBreaks\expandafter{\UrlBreaks\do\_\do\-\do\.\do\/\do\%}
\makeatletter
\g@addto@macro\normalsize{\abovedisplayskip 4pt plus 1pt minus 1pt\belowdisplayskip\abovedisplayskip
  \abovedisplayshortskip 0pt plus 1pt\belowdisplayshortskip 2pt plus 1pt minus 1pt}
\def\section{\@startsection{section}{1}{\z@}{1.0ex plus 0.6ex minus 0.3ex}%
  {0.4ex plus 0.3ex}{\normalfont\normalsize\centering\scshape}}
\def\subsection{\@startsection{subsection}{2}{\z@}{0.9ex plus 0.6ex minus 0.3ex}%
  {0.3ex plus 0.2ex}{\normalfont\normalsize\itshape}}
\let\IEEEmakecaption\@makecaption
\long\def\@makecaption#1#2{\ifx\@captype\@IEEEtablestring
\footnotesize\bgroup\par\centering\@IEEEtabletopskipstrut{\normalfont\footnotesize #1: \scshape #2}\par\addvspace{0.5\baselineskip}\egroup
\@IEEEtablecaptionsepspace\else\IEEEmakecaption{#1}{#2}\fi}
\makeatother

\newcommand{\Yhat}{\hat{\mathbf Y}}
\newcommand{\Zhat}{\hat{\mathbf Z}}

\newcommand{\kc}{\mkern-1mu}%
\newcommand{\kf}{\mkern-2mu}%

\begin{document}

\title{Optimal Planning of System Strength Resources to Meet Minimum System Strength Requirements}

\author{Bin~Liu,~\IEEEmembership{Senior~Member,~IEEE}%
  \thanks{Bin Liu, a Chartered Professional Engineer (CPEng) with Engineers Australia, is based in Sydney, NSW 2000, Australia \mbox{(e-mail:} \mbox{eeliubin@ieee.org}). This paper represents the views of the author only.}%
  \thanks{During the preparation of this manuscript, the author utilised Claude Code (Anthropic) solely as a drafting and coding aid. The conceptualisation, methodology, analysis, and conclusions of this work are entirely those of the author, who critically reviewed, verified, and edited all content and assumes full responsibility for the final publication.}}

\markboth{}{}

\IEEEaftertitletext{\vspace{-1.6\baselineskip}}%
\maketitle

\begin{abstract}
The retirement of large synchronous generators is reducing system strength, commonly measured by the three-phase fault level, in many power systems. Where the system operator specifies minimum three-phase fault levels at designated system strength nodes (SSNs), the system strength service provider, usually the transmission network service provider (TNSP), must decide where to install new system strength resources (SSRs) and how large they should be. This paper presents a mixed-integer linear programming (MILP) method that selects the least-cost locations and sizes of SSRs to meet the minimum fault level requirements under \mbox{N-1} conditions. Only fault current that meets operational requirements, such as those for protection, is credited, so grid-following inverter-based resources (IBRs) are not assumed to contribute to these requirements. The method is illustrated on a modified PJM 5-bus system, where exhaustive enumeration confirms that its solutions are globally optimal. Its scalability is then tested on the IEEE 118-bus system with 5 SSNs and 20 candidate sites. In both systems, the least-cost plan designed for system-normal conditions alone fails the \mbox{N-1} assessment, which shows that contingencies must be included in the planning.
\end{abstract}


\section{Introduction}\label{sec:intro}

\IEEEPARstart{S}{ystem} strength is the ability of the power system to maintain and control the voltage waveform at a given location, both in steady state and after a disturbance \cite{aemo_explained,electra315}, and it is commonly measured by the three-phase fault level in MVA. As synchronous units retire, fault levels fall, which can affect protection operation, voltage control and the stable operation of grid-following inverter-based resources (IBRs) \cite{badrzadeh2020,electra315,cigre_se20,nerc2017}. The Australian National Electricity Market (NEM) illustrates the pace of this change: nearly 40\% of its coal fleet has already retired, and nearly two-thirds of the remaining fleet is projected to retire by 2035. Utility-scale wind and solar capacity is projected to grow about five-fold to almost 120~GW by 2050 \cite{aemo_isp2026}. The Australian Energy Market Operator (AEMO) stresses that system security is critical through this transition, and it may identify system strength shortfalls against the minimum fault levels at system strength nodes (SSNs) in the NEM~\cite{aemo_tpss}.

In the NEM, the Australian Energy Market Commission's 2021 rule \emph{Efficient management of system strength on the power system} \cite{aemc2021} introduced a two-part system strength standard into the National Electricity Rules. The first part is a minimum three-phase fault level at each SSN, which must be sufficient for correct protection operation and stable voltage control, and for the system to remain stable after any credible contingency or protected event. The second part, the ``efficient level'', is the system strength needed to maintain stable voltage waveforms for projected IBRs. AEMO determines the SSNs and their minimum fault levels using its System Strength Requirements Methodology, which assesses normal operating conditions while allowing for a credible contingency or protected event \cite{aemo_ssrm}. Each year, AEMO publishes a pre-contingency and a post-contingency minimum for each node in its Transition Plan for System Security, which now incorporates the former System Strength Report \cite{aemo_tpss}. Since 2 December 2025, the System Strength Service Provider in each region, usually the transmission network service provider (TNSP), must plan to meet these minimum levels. North American and international guidance addresses similar concerns about protection and IBR stability at low fault levels \cite{nerc2017,cigre_se20}.

Several technologies can provide system strength, including synchronous condensers, existing synchronous machines and grid-forming batteries. The suitability of each depends on its fault response and on the applicable performance requirements \cite{aemo_tpss}. TNSPs can consider a portfolio of these technologies and revise it as costs and delivery times change. Whether grid-forming batteries can contribute to the minimum fault level requirements is still subject to technical demonstration \cite{aemo_tpss}. In South Australia, detailed electromagnetic transient (EMT) studies were used to size and locate synchronous condensers, and additional synchronous generators were still needed under the most onerous prior-outage and islanding conditions \cite{badrzadeh2020}. This experience shows that source locations and sizes must be chosen so that the requirements are met across a range of network conditions.

For new system strength resources (SSRs), the planning task is to choose the locations and sizes that meet the requirements at the least overall cost. Even a limited set of candidate sites gives a very large number of possible plans. With 20 candidate sites, each able to host either no source or one of, for example, four standard sizes, there are $5^{20} \approx 9.5\times10^{13}$ combinations. The \mbox{N-1} requirements add to this burden, because every plan must then be checked for each contingency studied. An optimisation approach instead searches for the least-cost plan directly and provides a starting point for detailed studies.

Fault levels are calculated with the bus impedance (Th\'evenin) method \cite{iec60909,grainger1994} from the fault current $I_f = cU_n/(\sqrt{3}|Z_{f\!f}|)$. Here $c$ is the voltage factor, $U_n$ is the nominal voltage and $Z_{f\!f}$ is the self-impedance of the faulted bus $f$. It is the diagonal entry of the bus impedance matrix $\mathbf Z_{\rm bus} = \mathbf Y_{\rm bus}^{-1}$, where the bus admittance matrix $\mathbf Y_{\rm bus}$ includes the source admittances (Section~\ref{sec:model}). Because $Z_{f\!f}$ is obtained by inverting a matrix that depends on which sources are installed, a fault level constraint is non-linear in the investment decisions, which is the central difficulty in optimising SSRs. For a future western Danish system, Marrazi \emph{et al.}~\cite{marrazi2018} and Jia \emph{et al.}~\cite{jia2018} minimise the cost of synchronous condensers subject to short-circuit ratio (SCR) targets at renewable connection points, which is a mixed-integer non-linear problem. Hadavi \emph{et al.}~\cite{hadavi2023} formulate the sizing and allocation of synchronous condensers with SCR constraints as a mixed-integer semidefinite (convex) programme and solve it to optimality on a modified IEEE 39-bus system. In operation, Chu and Teng~\cite{chu2021} add short-circuit current constraints to unit commitment and handle the same matrix-inverse non-linearity with a conservative linear approximation.

This paper proposes a mixed-integer linear programming (MILP) method that finds the least-cost locations and sizes of SSRs so that the minimum fault level at every SSN is met both with all network elements in service and after any single credible contingency (\mbox{N-1}), where only fault current that meets operational requirements, such as those for protection, is credited. The network equations of every fault and contingency scenario are written as exact linear constraints, which avoids the matrix inverse, so a standard solver returns a provably least-cost plan. The rest of the paper is organised as follows. Section~\ref{sec:method} presents the methodology, Section~\ref{sec:cases} evaluates it on the PJM 5-bus and IEEE 118-bus systems, and Section~\ref{sec:concl} concludes the paper.

\section{Methodology}\label{sec:method}
\subsection{Why the Location of SSRs Matters}\label{sec:why}

\begin{figure}[!t]
\centering
\includegraphics{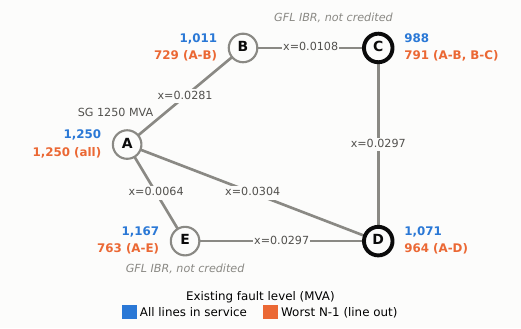}
\caption{PJM 5-bus system with the assumed future fleet.}
\label{fig:pjm}
\end{figure}

To illustrate why the location of SSRs matters, consider the PJM 5-bus system \cite{li2010,matpower}, which has five 230~kV buses (\mbox{A--E}) and six lines with $R/X = 0.1$ (Fig.~\ref{fig:pjm}). Its generator fleet is modified to represent a future with a high share of IBRs. Bus A retains one synchronous unit (Alta and Park City combined) contributing 1,250~MVA, which is the only credited source. Solitude (520~MW, bus C) and Brighton (600~MW, bus E) are replaced by grid-following solar and wind plant credited with 0~MVA, and Sundance (bus D) retires. Buses C and D are the SSNs, with the assumed pre- and post-contingency requirements given in Table~\ref{tab:pjm_assump}. In Fig.~\ref{fig:pjm}, bold rings mark the SSNs, SG is the synchronous unit, GFL means grid-following, reactances are in pu on a 100~MVA base, and the existing fault levels are shown beside each bus, with the lost line in brackets. The case studies in this paper are synthetic, and all cost parameters and candidate ratings are illustrative values used only to test the MILP formulation on standard test systems (PJM 5-bus and IEEE 118-bus). Neither the inputs nor the results are intended to represent real utility cost estimates, actual power systems or live regulatory assessments.

\begin{table}[!t]
\caption{PJM 5-Bus Assumptions (Synthetic, Illustrative)}
\label{tab:pjm_assump}
\centering
\footnotesize
\begin{tabular*}{\columnwidth}{@{\extracolsep{\fill}}>{\raggedleft\arraybackslash}p{0.27\columnwidth}>{\raggedleft\arraybackslash}p{0.68\columnwidth}@{}}
\toprule
Item & Value \\
\midrule
Credited sources & Synchronous unit at A, 1,250~MVA (IBRs at C and E: 0~MVA) \\
Minimum fault level, pre/post & SSN C: 2,400 / 2,100~MVA. SSN D: 2,300 / 2,000~MVA \\
Contingency set & Loss of each of the six lines (\mbox{N-1}) \\
Candidates & Buses \mbox{A--E}, at most one SSR per bus \\
Sizes & 300, 600, 900 or 1,200~MVA (synchronous condenser, $R/X = 0.05$) \\
Cost per SSR, $ax + b$ & $a = \$0.11$M/MVA, $b = \$40$M (illustrative). A 600~MVA unit costs \$106M \\
Location cost $d_k$ & A \$0M, B \$10M, C \$25M, D \$15M, E \$5M (artificial) \\
Fault calculation & $c = 1.0$. Loads and line charging neglected \\
\bottomrule
\end{tabular*}\par\smallskip
\parbox{\columnwidth}{Disclaimer: illustrative values used only to test the MILP formulation, not intended to represent real utility cost estimates, an actual power system or a live regulatory assessment.}
\end{table}

An SSR at an SSN adds its full contribution to that node's fault level. An SSR elsewhere contributes less, because of the network impedance between it and the SSN, and a contingency can change that impedance considerably. Table~\ref{tab:pjm_loc} illustrates this for a single 600~MVA SSR at each bus, where an SSR at B adds 505~MVA (84\% of its contribution) to C with all lines in service but only 179~MVA with line \mbox{B-C} out. A remote SSR retains at most 55\% of its 600~MVA under the worst contingency, whereas an SSR at the SSN retains all of it. A plan sized for system-normal conditions can therefore favour locations that fail under contingencies.

\begin{table}[!t]
\caption{SSN Fault Level Increase, PJM 5-Bus (MVA)}
\label{tab:pjm_loc}
\centering
\footnotesize
\begin{tabular*}{\columnwidth}{@{\extracolsep{\fill}}rrrrr@{}}
\toprule
SSR at & C, intact & C, worst \mbox{N-1} & D, intact & D, worst \mbox{N-1} \\
\midrule
A & 341 & 204 (\mbox{A-B}) & 412 & 321 (\mbox{A-D}) \\
B & 505 & \textbf{179} (\mbox{B-C}) & 447 & 329 (\mbox{C-D}) \\
C & \textbf{600} & \textbf{600} & 474 & 313 (\mbox{C-D}) \\
D & 406 & 215 (\mbox{C-D}) & \textbf{600} & \textbf{600} \\
E & 345 & 217 (\mbox{A-B}) & 433 & 330 (\mbox{D-E}) \\
\bottomrule
\end{tabular*}
\end{table}

With only the unit at A credited, both SSNs fall well short of their requirements in every network state. Bus C has 988~MVA with all lines in service (2,400~MVA required) and, at worst, 791~MVA with \mbox{A-B} or \mbox{B-C} out (2,100~MVA required). Bus D has 1,071~MVA with all lines in service (2,300~MVA required) and, at worst, 964~MVA with \mbox{A-D} out (2,000~MVA required). A single 600~MVA SSR cannot close these gaps, even at the SSN itself (Table~\ref{tab:pjm_loc}), so larger or additional SSRs are needed, and their best locations and sizes are not obvious.

The planning problem, which has four elements, is to find the locations and sizes of new SSRs that minimise the total cost. Here an SSR is plant that provides, at its connection point, fault current that meets operational requirements, such as those for protection, and its size is its fault level contribution in MVA. (i) The fault level at each SSN must meet its minimum, counting only such fault current. (ii) Each SSR costs $ax+b$ plus a location-dependent connection cost, where $x$ is its size, $a$ the cost per MVA and $b$ the fixed cost. (iii) The chosen locations should support overall network performance and reliability. (iv) The requirements must be met with all elements in service and after any single credible contingency (\mbox{N-1}). The scope of this paper is limited to the \textbf{minimum fault level requirement}. The efficient level, which is not addressed here, is assessed at the connection points of projected IBRs rather than at the SSNs, possibly with EMT studies \cite{aemo_ssrm}.

The method differs from \cite{marrazi2018,jia2018,hadavi2023,chu2021} in four respects.
\begin{enumerate}
\item The constraints are written on the fault level in MVA at the SSNs, in the form in which AEMO specifies the requirements \cite{aemo_ssrm}, rather than on the SCR\mbox{~\cite{marrazi2018,jia2018,hadavi2023}}.
\item Both the pre- and post-contingency requirements are enforced under \mbox{N-1}.
\item The cost includes fixed, per-MVA and location-dependent terms.
\item The network equations are exact linear constraints, with one copy of the bus voltages for each fault scenario. Only the step from the complex fault current to its magnitude is approximated, and conservatively, so a standard MILP solver returns a provably least-cost plan rather than a heuristic one.
\end{enumerate}

\subsection{Overview of the Proposed Approach}\label{sec:approach}
In this paper, existing grid-following IBRs are conservatively credited with 0~MVA, and the candidate sources are synchronous condensers. Grid-forming plant can be added as a candidate once its contribution to the minimum level is accepted. The method consists of the following steps.
\begin{enumerate}
\item Build the bus admittance matrix $\mathbf Y^{c}$ of the lines and transformers, excluding sources, for each network state $c$. The states are the intact network ($c=0$) and each contingency in the modelled set $\mathcal C$.
\item Represent each credited existing source (at present, synchronous machines) and each candidate SSR by its fault level contribution $S$ (MVA) and its $R/X$ ratio, and convert these into a Norton admittance (Section~\ref{sec:model}).
\item For each SSN $f$ in the set $\mathcal F$ of SSNs, take the pre-contingency requirement $F^{\rm pre}_f$, which applies for $c=0$, and the post-contingency requirement $F^{\rm post}_f$, which applies for $c\in\mathcal C$.
\item Define the set of candidate buses $\mathcal K$, the set of size options $\mathcal M$, the cost coefficients $a$ and $b$, and the location cost $d_k$ of each candidate bus $k$.
\item Form the set of scenarios $\mathcal S=\{(f,c): f\in\mathcal F, c\in\{0\}\cup\mathcal C\}$, one for each SSN in each network state, each with its own bus voltage variables.
\item Solve the MILP \eqref{eq:obj}--\eqref{eq:proj} for the least-cost plan.
\item Optionally, maximise the worst normalised margin among the plans that cost no more than $(1+\varepsilon)$ times the minimum (Section~\ref{sec:perf}).
\item Recompute every fault level exactly with the bus impedance matrix $\Zhat$, which includes the sources (Section~\ref{sec:model}), and check the plan against every credible single contingency. If any contingency outside $\mathcal C$ violates a requirement, add it to $\mathcal C$ and return to step~5.
\item If required, repeat the steps as sensitivity studies for other requirements, costs, candidate and contingency sets and crediting rules.
\end{enumerate}

\subsection{Fault Level Model}\label{sec:model}

Each credited source is modelled as a network feeder \cite{iec60909,powerfactory}, that is, an EMF $c$ behind an impedance, where the voltage factor $c$ is the pre-fault voltage in per unit. A source with fault level contribution $S$ (MVA) and $R/X$ ratio $\rho$ has the per-unit impedance $z$ and admittance $y$
\[
z = cS_{\rm base}(\rho + j)\big/\big(S\sqrt{1+\rho^2}\,\big),\qquad y = 1/z ,
\]
where $S_{\rm base}$ is the system base (MVA) and $j$ is the imaginary unit. Connected alone, the source then supplies the current $c/|z| = S/S_{\rm base}$, which is a fault level of exactly $S$. For a synchronous condenser, $S \approx cS_{\rm rated}/x''_d$, where $S_{\rm rated}$ is its rating (MVA) and $x''_d$ is its subtransient reactance in per unit of that rating. A grid-following IBR has $S = 0$ for the minimum level, whatever fault current it injects. An accepted grid-forming source would have $S \approx k_I S_{\rm rated}$, where $k_I$ is its fault current capability in per unit of rated current.

Let $\mathbf y^{\rm src} = \mathbf y^{E} + \mathbf y^{\rm new}(u)$ be the vector of Norton admittances of all credited sources, with entry $y^{\rm src}_i$ at bus $i$ (zero where there is no source). Here $\mathbf y^{E}$ holds the existing sources and $\mathbf y^{\rm new}(u)$ the SSRs installed under plan $u$, the binary decisions of Section~\ref{sec:form}. For network state $c$,
\[
\Yhat^{c}(u) = \mathbf Y^{c} + \mathrm{diag}\big(\mathbf y^{\rm src}\big), \qquad
\Zhat^{c}(u) = \big(\Yhat^{c}(u)\big)^{-1}.
\]
Here $\mathrm{diag}(\cdot)$ denotes the diagonal matrix formed from a vector, and the entries in row $i$ and column $j$ of $\Yhat^{c}$ and of the bus impedance matrix $\Zhat^{c}$ are written $\hat Y^{c}_{i\kc j}$ and $\hat Z^{c}_{i\kc j}$. Because the source admittances are included, the diagonal entry $\hat Z^{c}_{f\!f}(u)$ is the Th\'evenin impedance seen from a fault at bus $f$. %

Each source is represented as a current source $cy^{\rm src}_i$ in parallel with its admittance $y^{\rm src}_i$. During a bolted fault at bus $f$, which draws the complex current $I_f$ (per unit) out of the network, the vector of bus voltages $\mathbf V$ satisfies
\[
\Yhat^{c}\mathbf V = c\mathbf y^{\rm src} - \mathbf e_fI_f
\quad\Longrightarrow\quad
\mathbf V = c\mathbf 1 - \Zhat^{c}_{:\kc,\kc f}I_f ,
\]
where $\mathbf e_f$ is the unit vector with 1 at bus $f$, $\mathbf 1$ is the all-ones vector and $\Zhat^{c}_{:\kc,\kc f}$ is column $f$ of $\Zhat^{c}$. This holds because $\Yhat^{c}(c\mathbf 1) = c\mathbf y^{\rm src}$ when the rows of $\mathbf Y^{c}$ sum to zero, which means that, with no load and equal EMFs, every pre-fault voltage equals $c$. The fault forces $V_f = 0$, so
\[
I_f = c/\hat Z^{c}_{f\!f}(u), \qquad V_i = c\big(1 - \hat Z^{c}_{i\kf f}/\hat Z^{c}_{f\!f}\big),
\]
where $V_i$ is the voltage at bus $i$, and the fault level is $|I_f|S_{\rm base}$~MVA. The same current can also be obtained without the inverse. Row $f$ of the nodal equation above is $\Yhat^{c}_{f\kf,\kc :}\mathbf V = cy^{\rm src}_f - I_f$, where $\Yhat^{c}_{f\kf,\kc :}$ denotes row $f$ of $\Yhat^{c}$, and it gives
\[
I_f = cy^{\rm src}_f - \Yhat^{c}_{f\kf,\kc :}\mathbf V .
\]
Since $V_f = 0$, the diagonal term $\hat Y^{c}_{f\!f}V_f$ vanishes. The fault current $I_f$ is therefore the current $cy^{\rm src}_f$ of the source at bus $f$ plus the currents $-\hat Y^{c}_{f\kf j}V_j$ that flow into bus $f$ through the lines from its neighbouring buses $j$. The formulation uses this row form in \eqref{eq:if} because it is linear in $\mathbf V$ and needs no matrix inverse. It is equivalent to a branch-current formulation but needs fewer variables.

\subsection{Optimisation Formulation}\label{sec:form}

The admittance of an SSR is proportional to its size ($y \propto S$), so with a continuous size the product $y\cdot V$ would be bilinear and could not be linearised exactly. Sizes are therefore discretised, which matches practice, since units come in standard ratings. A binary variable $u_{k\kc,\kc m}$ indicates that size $S_m$ is installed at bus $k$, giving the capacity $x_k = \sum_m S_m u_{k\kc,\kc m}$ and the cost $C_k = ax_k + (b + d_k)\sum_m u_{k\kc,\kc m}$. The fixed cost $b$ and the location cost $d_k$ are thus incurred only if an SSR is built at $k$. A finer size grid can use a binary expansion $x_k = \Delta\sum_{\ell} 2^{\ell} v_{k\kc,\kc\ell}$, where $\Delta$ is the size step and the binary digits $v_{k\kc,\kc\ell}$ are indexed by $\ell$, with a build indicator $u_k \ge v_{k\kc,\kc\ell}$. This reduces the number of binary variables, as in the exact linearisation of transformer tap changers in \cite{wu2017oltc}, and all products remain of the form binary $\times$ continuous.

\begin{figure}[!t]
\centering
\includegraphics{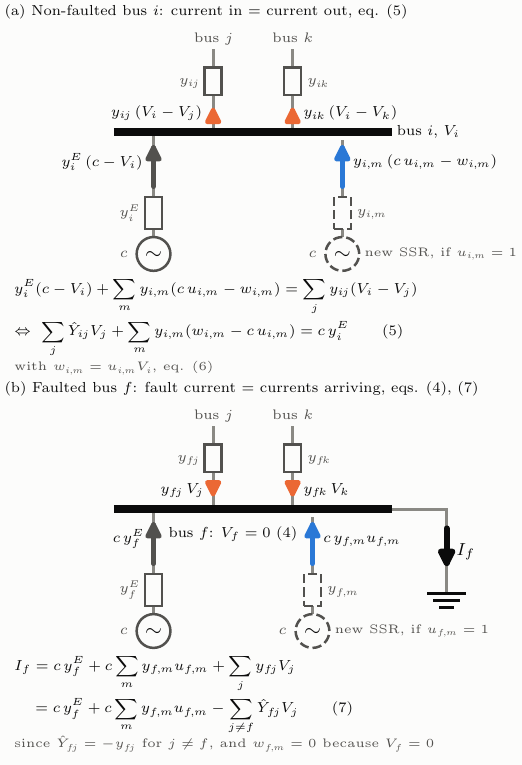}
\caption{Currents in \eqref{eq:vf}--\eqref{eq:if} at (a) a non-faulted bus and (b) the faulted bus.}
\label{fig:kcl}
\end{figure}

The notation is as follows. $\mathcal N$: set of buses. $\mathcal K\subseteq\mathcal N$: candidate buses for SSRs. $\mathcal M$: size options. $y_{k\kc,\kc m}$: admittance of size option $m$ at bus $k$. $\Yhat^{c} = \mathbf Y^{c} + \mathrm{diag}(\mathbf y^{E})$: here the admittance matrix with the existing credited sources only, since new SSRs enter through $u$. $F_s$: requirement of scenario $s=(f,c)$, equal to $F^{\rm pre}_f$ if $c=0$ and $F^{\rm post}_f$ otherwise. $V^{s}_i\in\mathbb C$: bus voltages in scenario $s$. $w^{s}_{i\kc,\kc m} = u_{i\kc,\kc m}V^{s}_i$: auxiliary products. The problem is
\begin{align}
&\textstyle\min_{u\kc,\kc V\kc,\kc w}\ \sum_{k\in\mathcal K}\sum_{m\in\mathcal M}\left(a S_m + b + d_k\right)u_{k\kc,\kc m} \label{eq:obj}\\
&\text{s.t.}\quad\textstyle\sum_{m} u_{k\kc,\kc m} \le 1, \quad \forall k\in\mathcal K, \label{eq:one}\\
&\textstyle\sum_{k\in\mathcal K}\sum_{m\in\mathcal M} u_{k\kc,\kc m}\le N_{\max}, \tag{\the\numexpr\value{equation}+1\relax a}\label{eq:nmax}\\
&u_{k\kc,\kc m}=0, \quad \forall k\in\mathcal K^{\rm ex}, m\in\mathcal M, \tag{\the\numexpr\value{equation}+1\relax b}\label{eq:excl}\\
&\textstyle\sum_{m} u_{k\kc,\kc m}=1, \quad \forall k\in\mathcal K^{\rm fix}. \tag{\the\numexpr\value{equation}+1\relax c}\label{eq:forced}
\end{align}
\stepcounter{equation}%
Constraint \eqref{eq:one} allows at most one size at each candidate bus. Constraints \eqref{eq:nmax}--\eqref{eq:forced} are optional, where \eqref{eq:nmax} limits the number of new SSRs to $N_{\max}$. Constraint \eqref{eq:excl} excludes SSRs from the buses $\mathcal K^{\rm ex}\subseteq\mathcal K$, for example because of land or access limits. Constraint \eqref{eq:forced} requires an SSR at each of the forced buses $\mathcal K^{\rm fix}\subseteq\mathcal K$, for example for a committed project, with $\mathcal K^{\rm ex}\cap\mathcal K^{\rm fix}=\emptyset$. For every scenario $s=(f,c)\in\mathcal S$, the constraints are
\begin{align}
& V^{s}_f = 0, \label{eq:vf}\\
& \textstyle\sum_{j}\hat Y^{c}_{i\kc j}V^{s}_j + \sum_{m} y_{i\kc,\kc m}\left(w^{s}_{i\kc,\kc m} - cu_{i\kc,\kc m}\right) = cy^{E}_i,\;\forall i\ne f, \label{eq:kcl}\\
& w^{s}_{i\kc,\kc m} = u_{i\kc,\kc m}V^{s}_i \quad \text{(linearised by \eqref{eq:bigm})}, \label{eq:w}\\
& I^{s}_f = cy^{E}_f + c\textstyle\sum_{m} y_{f\kf,\kc m}u_{f\kf,\kc m} - \sum_{j\ne f}\hat Y^{c}_{f\kf j}V^{s}_j . \label{eq:if}
\end{align}
Equation~\eqref{eq:kcl} is Kirchhoff's current law at each non-faulted bus, where existing sources and installed SSRs inject the Norton currents $y(c - V)$. Equation~\eqref{eq:if} is the row form derived in Section~\ref{sec:model}. For a fixed $u$, \eqref{eq:vf}--\eqref{eq:if} give exactly $I^{s}_f = c/\hat Z^{c}_{f\!f}(u)$. Fig.~\ref{fig:kcl} shows these currents, with existing sources in grey, new SSRs in blue and lines in orange.

For a binary $u$ and a continuous $v\in[-M,M]$, where $M$ bounds the magnitude of $v$, the product $w=uv$ is represented exactly by four linear inequalities \cite{glover1975}, which are applied to the real and imaginary parts of each $w^{s}_{i\kc,\kc m}$:
\begin{equation}
{-}M u \le w \le M u,\;\; {-}M(1-u)\le v - w \le M(1-u). \label{eq:bigm}
\end{equation}
During a fault, $V_i = c(1 - \hat Z_{i\kf f}/\hat Z_{f\!f})$, whose magnitude cannot exceed $c$ when all impedances share one $R/X$ ratio and stays close to $c$ otherwise. The formulation therefore uses $M = 1.2c$, which leaves a margin above this bound. For a fixed $u$, \eqref{eq:vf}--\eqref{eq:if} have a unique solution, so the MILP represents $I_f = c/\hat Z_{f\!f}(u)$ exactly without the inverse.

The fault level requirement $|I^{s}_f|S_{\rm base}\ge F_s$ defines a non-convex set. It is therefore replaced by the linear constraint
\begin{equation}
\mathrm{Re}\left(I^{s}_f e^{-j\varphi_s}\right) \ge F_s/S_{\rm base}, \label{eq:proj}
\end{equation}
which bounds the component of $I^{s}_f$ along the direction $\varphi_s$, the angle of the fault current in the base case without new SSRs. Since $|I|\ge \mathrm{Re}(I e^{-j\varphi})$ for any angle $\varphi$, every solution that satisfies \eqref{eq:proj} meets the requirement, so \eqref{eq:proj} is a conservative approximation of the original constraint. The projection understates the fault current by $|I^{s}_f| - \mathrm{Re}(I^{s}_f e^{-j\varphi_s}) = |I^{s}_f|(1-\cos\Delta\theta)$, where $\Delta\theta = \arg I^{s}_f - \varphi_s$ is the shift in current angle caused by the new SSRs. With a common $R/X$ ratio, $\Delta\theta = 0$ and \eqref{eq:proj} is exact, while in transmission networks where the $X/R$ ratios are high and similar, the shift is expected to be small. Where the $R/X$ ratios differ widely, $\varphi_s$ can be updated from the solution and the problem re-solved (Section~\ref{sec:ieee118}).

The planning criterion is \mbox{N-1}, so the requirements must be met with all elements in service and after any single credible contingency. This matches how the minimum fault level requirements are assessed, namely for normal operating conditions allowing for a credible contingency \cite[\S4.7]{aemo_ssrm}. Prior-outage (\mbox{N-1-1}) conditions are not modelled, since they are generally managed through operational limit advice \cite[\S4.7]{aemo_ssrm}. However, the system operator may also identify critical planned outages, during which the service provider is expected to maintain the minimum level \cite[\S4.5]{aemo_ssrm}, and such an outage can be added as a further network state. Each contingency in the modelled set $\mathcal C$ has its own $\mathbf Y^{c}$ and its own copy of \eqref{eq:vf}--\eqref{eq:proj} with the post-contingency requirement. The decisions $u$ are shared, so one plan must satisfy all $|\mathcal F|(1+|\mathcal C|)$ scenarios.

The model grows with $|\mathcal C|$, since every contingency adds $|\mathcal F|$ scenarios, each with its own copy of the bus voltages. In a large network, however, most single contingencies are electrically remote from the SSNs, so they change the SSN fault levels little and do not bind. The modelled set $\mathcal C$ is therefore a subset of critical contingencies, namely, for each SSN, those that most reduce its fault level without new SSRs, together with others spread across the network. The post-check in step~8, which needs only one factorisation of $\Yhat^{c}$ per contingency, adds any violated contingency to $\mathcal C$ until none remains, so the final plan meets the requirements under every credible single contingency. While this paper models branch contingencies in a single planning year, the formulation extends directly to single generator contingencies and to multi-year staging. A generator contingency removes the unit from $\mathbf y^{E}$ in that scenario, and staging indexes $u$ by year $\tau$ with $u_{k\kc,\kc m\kc,\kc\tau}\ge u_{k\kc,\kc m\kc,\kc\tau-1}$.

\subsection{Network Performance and Solution}\label{sec:perf}

Least cost alone can return plans that only just meet the requirements (Case~1, Section~\ref{sec:pjm}). Two mechanisms favour better locations. The first is the location cost $d_k$ in \eqref{eq:obj}, which captures connection-point factors such as spare bays, land, easements and access to the transmission backbone. The second is an optional stage~2, which maximises the worst normalised margin $t = \min_{s}(|I^{s}_f|S_{\rm base}-F_s)/F_s$ across all SSNs and contingencies. Stage~2 is subject to \eqref{eq:one}--\eqref{eq:bigm}, to $\mathrm{Re}(I^{s}_f e^{-j\varphi_s}) \ge (1+t)F_s/S_{\rm base}$ for all $s$, and to $\sum_{k\kc,\kc m} C_{k\kc,\kc m}u_{k\kc,\kc m}\le(1+\varepsilon)C^\ast$. Here $C_{k\kc,\kc m} = aS_m + b + d_k$ is the cost of option $m$ at bus $k$ in \eqref{eq:obj}, $C^\ast$ is the least cost found from \eqref{eq:obj}--\eqref{eq:proj}, and $\varepsilon$ is the allowed relative increase in cost. The margin $t$ serves as a proxy for robustness to forecast and modelling errors \cite[\S4.6]{aemo_ssrm}. Fault levels at other buses, or SCRs at IBR connection points, can be added as extra scenarios with zero or soft requirements.

Each scenario adds $2|\mathcal N| + 2|\mathcal O|$ continuous variables, which are the real and imaginary parts of $V^{s}_i$ and $w^{s}_{i\kc,\kc m}$. It also adds $2(|\mathcal N|-1) + 8|\mathcal O| + 1$ constraints from \eqref{eq:kcl}, \eqref{eq:bigm} and \eqref{eq:proj}. Here $|\mathcal O| = |\mathcal K||\mathcal M|$ is the number of candidate options (pairs of candidate bus and size), which is also the number of binary variables and does not grow with the number of scenarios. The scenarios are linked only through $u$, a block structure that decomposition methods could exploit for very large systems. The model is written in Linopy \cite{linopy} and solved with HiGHS \cite{highs}.

\section{Case Studies}\label{sec:cases}

\begin{table}[!t]
\caption{Model Size and Computation Time}
\label{tab:comp}
\centering
\footnotesize
\setlength{\tabcolsep}{3.5pt}
\begin{tabular*}{\columnwidth}{@{\extracolsep{\fill}}rrrrrrr@{}}
\toprule
Case & Scen. & Variables & Constr. & Build (s) & Solve (s) & Result \\
\midrule
\multicolumn{7}{@{}l}{\emph{PJM 5-bus, 20 binary variables}} \\
1 & 2 & 120 & 343 & 0.8 & 0.5 & \$303M \\
2 & 14 & 720 & 2,371 & 0.5 & 1.9 & \$318M \\
3 & 14 & 720 & 2,371 & 0.5 & 1.2 & \$318M \\
4 & 14 & 721 & 2,372 & 1.0 & 3.9 & \$318M \\
5 & 14 & 720 & 2,371 & 0.5 & 1.2 & \$204M \\
\multicolumn{7}{@{}l}{\emph{IEEE 118-bus, 80 binary variables}} \\
6 & 50 & 19,880 & 43,771 & 10.9 & 252.2 & \$681M \\
7 & 5 & 2,060 & 4,396 & 1.9 & 117.6 & \$582M \\
8 & 50 & 19,880 & 43,771 & 8.1 & 13.6 & infeasible \\
8 ($-2$\%) & 50 & 19,880 & 43,771 & 7.3 & 14.8 & infeasible \\
9 & 50 & 19,880 & 43,776 & 7.4 & 0.3 & infeasible \\
\bottomrule
\end{tabular*}
\end{table}

\begin{table*}[!t]
\caption{Optimal Plans, PJM 5-Bus}
\label{tab:pjm_res}
\centering
\footnotesize
\setlength{\tabcolsep}{4pt}
\begin{tabular*}{\textwidth}{@{\extracolsep{\fill}}r>{\raggedleft\arraybackslash}p{0.195\textwidth}rrrrr@{}}
\toprule
Case & Requirements enforced & Location cost & Optimal plan (MVA @ bus) & Total SSR & Cost & Worst margin \\
\midrule
1 & Pre-contingency only & yes & 600 @ A + 1,200 @ C & 1,800~MVA & \$303M & $-7.5$\% ($-150.5$~MVA) \\
2 & Pre + post (\mbox{N-1}) & yes & 1,200 @ C + 600 @ D & 1,800~MVA & \textbf{\$318M} & $+7.0$\% ($+139.5$~MVA) \\
3 & Pre + post (\mbox{N-1}) & no & 1,200 @ C + 600 @ D & 1,800~MVA & \$278M excl.\ (\$318M incl.) & $+7.0$\% ($+139.5$~MVA) \\
4 & As Case 2 + stage 2, $\varepsilon = 10$\% & yes & 1,200 @ C + 600 @ D & 1,800~MVA & \$318M & $+7.0$\% ($+139.5$~MVA) \\
5 & As Case 2, GFL IBRs credited (incorrect) & yes & 300 @ A + 600 @ C & 900~MVA & \$204M & $\mathbf{-28.5}$\textbf{\%} ($-598.5$~MVA) \\
\bottomrule
\end{tabular*}
\end{table*}

The PJM 5-bus system is used to examine the method under different planning assumptions and to validate it by exhaustive enumeration, and the IEEE 118-bus system is used to test its scalability. Both case studies are synthetic, with illustrative cost parameters and candidate ratings, and the disclaimer in Section~\ref{sec:why} applies to all results. All models were solved with HiGHS 1.15.1 \cite{highs} through Linopy 0.9.1 \cite{linopy} (Python 3.14) on a desktop computer with an Intel Core i9-9900 CPU (8 cores, 3.1~GHz) and 32~GB of RAM. A relative MIP gap of zero was used, so every plan is proven optimal for the MILP, and the fault levels of every solution were then recomputed exactly as $c/\hat Z_{f\!f}$. Table~\ref{tab:comp} gives the model size and computation time of each case, including the time taken to build the model.

\subsection{PJM 5-Bus System: Effectiveness and Validation}\label{sec:pjm}

Five cases are studied (Table~\ref{tab:pjm_res}), where Case~4 is Case~2 followed by stage~2 with $\varepsilon = 10$\%. Case~5 is Case~2 with the grid-following IBRs (incorrectly) credited. For every case, the worst margin is the normalised margin $t$ of Section~\ref{sec:perf}, assessed over all \mbox{N-1} scenarios with only the credited sources, regardless of which requirements the case enforces.

\begin{figure}[!t]
\centering
\includegraphics{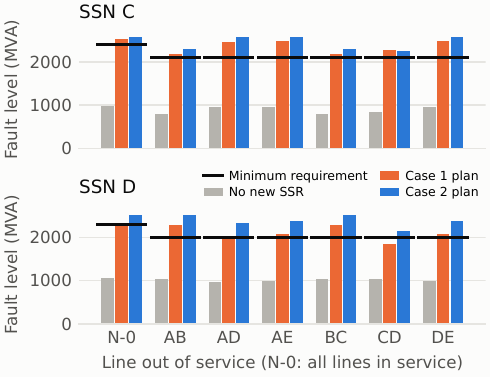}
\caption{SSN fault levels in the PJM 5-bus system under \mbox{N-0} and \mbox{N-1}.}
\label{fig:ssnfl}
\end{figure}

With only the pre-contingency requirements (Case~1), the least-cost plan is 1,200~MVA at C plus 600~MVA at A (\$303M). The second unit goes to A, the site with zero location cost, and the plan only just meets the requirements with all lines in service ($+0.8$~MVA at D). When the plan is tested against the \mbox{N-1} scenarios (orange bars in Fig.~\ref{fig:ssnfl}), it fails in one of them. With line \mbox{C-D} out, D has 1,849~MVA against a requirement of 2,000~MVA, because D is then supplied only through A and E, so the unit at C must reach it the long way round. Enforcing \mbox{N-1} (Case~2) keeps the total at 1,800~MVA but moves the 600~MVA unit from A to D (Table~\ref{tab:pjm_res}). This costs \$15M (+5\%) more, exactly the difference in location cost, and raises the worst margin from $-7.5$\% to $+7.0$\%. Under \mbox{N-1}, each SSN hosts its own unit, because only an SSR at the SSN keeps its full contribution under every contingency (Table~\ref{tab:pjm_loc}).

Without location costs (Case~3), the \mbox{N-1} optimum is the same plan (\$278M before location costs), because the shortfalls force the SSRs to the SSNs. Location costs do shape the pre-contingency plan, in which the inexpensive site A suffices with all lines in service, and that choice is what makes Case~1 fail \mbox{N-1}.

With up to 10\% extra cost allowed (Case~4, $\le$ \$349.8M), stage~2 finds no plan with a better worst margin than the 7.0\% of Case~2. The cheapest plan with a larger margin (1,200~MVA at C plus 900~MVA at D, \$351M) lies just above this limit. Stage~2 thus quantifies how much margin a given extra spend can buy. %

A conventional short-circuit model, as in Case~5, would credit the solar plant at C and the wind farm at E with about 1.0~pu fault current (520 and 600~MVA). Doing so reduces the worst apparent shortfall from 1,412 to 572~MVA, and the optimiser then builds only 300~MVA at A plus 600~MVA at C (\$204M). Assessed correctly, this plan fails all 14 scenarios, with shortfalls of up to 633~MVA ($-26.4$\%) at C with all lines in service and up to 28.5\% with \mbox{A-B} or \mbox{B-C} out. The incorrect crediting rule therefore halves the SSR capacity built, from 1,800 to 900~MVA, and leaves every scenario short of its requirement.

As validation, exhaustive enumeration of all $5^5 = 3{,}125$ plans, each evaluated with the exact $|I_f| = c/|\hat Z_{f\!f}|$, finds 2,524, 1,411 and 1,411 feasible plans in Cases~1--3, respectively, and the same optima as the MILP (\$303M, \$318M and \$278M). The MILP fault levels match the exact values to within $10^{-10}$~MVA, and the projection \eqref{eq:proj} understates the fault levels by at most 0.004\%.

\subsection{IEEE 118-Bus System: Scalability}\label{sec:ieee118}

The IEEE 118-bus test case \cite{pstca,matpower} has 118 buses at 138, 161 and 345~kV and 186 branches, and its transformer taps, line charging and loads are neglected. The ten synchronous units of at least 300~MW, at buses 10, 25, 26, 49, 65, 66, 69, 80, 89 and 100, are retained. Each is credited with $S = P_{\max}/(0.85 \times 0.2)$, where $P_{\max}$ is its maximum output (MW), which corresponds to $x''_d = 0.2$~pu on a rating at 0.85 power factor. Rounded to 10~MVA, this gives 1,790 to 4,740~MVA per unit and 29,490~MVA in total. The other 44 units (4,954~MW) are replaced by grid-following IBRs, which are not credited.

The planning inputs follow simple, reproducible rules, where the SSNs (Table~\ref{tab:ssn118}, fault levels without new SSRs) are the five meshed load buses with the lowest intact fault level that are at least four branches apart. A bus is meshed if it is not at the end of a branch whose loss would island part of the network. The requirements are 1.5 times (pre-contingency) and 1.3 times (post-contingency) the intact fault level, rounded up to the nearest 50~MVA. The 20 candidate sites (Table~\ref{tab:cand118}, SSNs in bold) are the five SSNs plus, for each SSN, the three best-connected buses within two branches of it. They have artificial location costs and use the sizes and cost function of Table~\ref{tab:pjm_assump}, with at most seven SSRs allowed ($N_{\max} = 7$). The planning criterion is \mbox{N-1} over all 186 single-branch contingencies, but, as described in Section~\ref{sec:form}, the MILP models only a set $\mathcal C$ of nine critical contingencies spread across the network (Table~\ref{tab:out118})\footnote{The buses are divided into nine regions by $k$-means clustering of their positions in a distance-preserving graph layout. In each region, the selected contingency is the non-islanding branch contingency that most reduces the fault level of the region's SSN or, if the region has no SSN, of any bus in the region.}. Each of them reduces the fault level at its critical bus without new SSRs by 38--73\% (its criticality). The optimal plan is then screened exactly against all 186 single-branch contingencies. If any of them leaves an SSN below its post-contingency requirement, that contingency is added to $\mathcal C$ and the MILP is re-solved.

\begin{table}[!t]
\caption{SSN Fault Levels, IEEE 118-Bus (MVA)}
\label{tab:ssn118}
\centering
\footnotesize
\begin{tabular*}{\columnwidth}{@{\extracolsep{\fill}}rrrrr@{}}
\toprule
SSN (138 kV) & Pre req. & Post req. & Intact & Worst \mbox{N-1} (contingency) \\
\midrule
Bus 107 & 800 & 700 & 527 & 325 (105--107) \\
Bus 43 & 950 & 850 & 616 & 210 (34--43) \\
Bus 21 & 950 & 850 & 632 & 305 (20--21) \\
Bus 72 & 1,000 & 850 & 640 & 332 (70--71) \\
Bus 53 & 1,150 & 1,000 & 734 & 296 (53--54) \\
\bottomrule
\end{tabular*}
\end{table}

\begin{table}[!t]
\caption{Candidate Buses and Costs $d_k$, IEEE 118-Bus (\$M)}
\label{tab:cand118}
\centering
\footnotesize
\begin{tabular*}{\columnwidth}{@{\extracolsep{\fill}}rrrrrrrr@{}}
\toprule
Bus & $d_k$ & Bus & $d_k$ & Bus & $d_k$ & Bus & $d_k$ \\
\midrule
\textbf{107} & 10 & 105 & 25 & 34 & 0 & 70 & 0 \\
\textbf{43} & 25 & 103 & 5 & 23 & 0 & 24 & 25 \\
\textbf{21} & 15 & 37 & 20 & 20 & 15 & 71 & 0 \\
\textbf{72} & 25 & 19 & 15 & 22 & 20 & 49 & 10 \\
\textbf{53} & 10 & 100 & 5 & 59 & 15 & 54 & 25 \\
\bottomrule
\end{tabular*}
\end{table}

\begin{table}[!t]
\caption{Modelled Contingencies, IEEE 118-Bus}
\label{tab:out118}
\centering
\footnotesize
\begin{tabular*}{\columnwidth}{@{\extracolsep{\fill}}rrrr@{}}
\toprule
Region & Branch & Critical bus & Criticality \\
\midrule
1 & 70--71 & SSN 72 & 48\% \\
2 & 20--21 & SSN 21 & 52\% \\
3 & 34--43 & SSN 43 & 66\% \\
4 & 53--54 & SSN 53 & 60\% \\
5 & 77--78 & Bus 78 & 70\% \\
6 & 19--20 & Bus 20 (also 52\% at SSN 21) & 67\% \\
7 & 92--102 & Bus 102 & 73\% \\
8 & 105--107 & SSN 107 & 38\% \\
9 & 64--65 & Bus 64 & 68\% \\
\bottomrule
\end{tabular*}
\end{table}

\begin{table}[!t]
\caption{Optimal Plans, IEEE 118-Bus}
\label{tab:res118}
\centering
\footnotesize
\begin{tabular*}{\columnwidth}{@{\extracolsep{\fill}}rrrrr@{}}
\toprule
Case & 6 & 7 & 8 & 9 \\
\midrule
\multicolumn{5}{@{}l}{\emph{Requirements and limits}} \\
Pre-contingency & yes & yes & yes & yes \\
Post-contingency (\mbox{N-1}) & yes & no & yes & yes \\
SSN sites & allowed & allowed & allowed & excluded \\
$N_{\max}$ & 7 & 7 & 4 & 7 \\
\midrule
\multicolumn{3}{@{}l}{\emph{Optimal plan, SSR size (MVA)}} & infeasible & infeasible \\
Bus 107 & 600 & 300 & & \\
Bus 43 & 900 & 600 & & \\
Bus 21 & 600 & 600 & & \\
Bus 72 & 600 & 600 & & \\
Bus 53 & 900 & 600 & & \\
Total SSR & 3,600 & 2,700 & & \\
\midrule
Cost & \textbf{\$681M} & \$582M & -- & -- \\
Worst margin & $+6.7$\% & $-11.3$\% & -- & -- \\
Worst margin (MVA) & $+57$ & $-79$ & -- & -- \\
\bottomrule
\end{tabular*}
\end{table}

\begin{figure}[!t]
\centering
\includegraphics{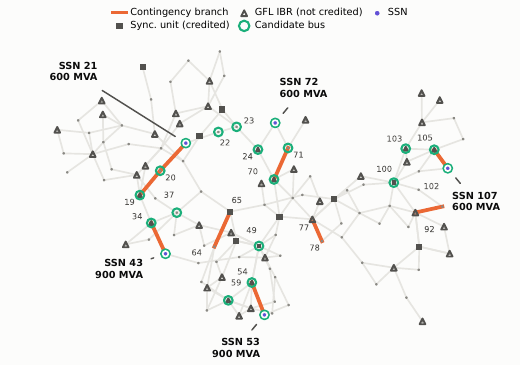}
\caption{Optimal plan for the IEEE 118-bus system (Case~6).}
\label{fig:map118}
\end{figure}

Four cases are studied (Table~\ref{tab:res118}). The \mbox{N-1} plan (Case~6) installs five SSRs with 3,600~MVA in total, one at each SSN (bold labels in Fig.~\ref{fig:map118}, where small numbers are the other buses of Tables~\ref{tab:cand118} and~\ref{tab:out118}). None of the 15 other candidates is selected, not even those with zero location cost. The binding scenarios are at bus 21 with branch \mbox{20--21} or \mbox{19--20} out ($+57$~MVA). Branch \mbox{19--20} lies in a region without an SSN, but its loss also reduces the fault level at bus 21 by 52\%. The other contingencies selected in such regions change the SSN fault levels by at most 8\% and do not bind, but they extend the modelled set across the whole network.

Screening the Case~6 plan against all 186 single-branch contingencies finds no missed contingency, so the plan meets the post-contingency requirements under every single-branch contingency without a re-solve. Seven of these contingencies only disconnect radial buses without a credited source and leave the SSN fault levels unchanged. Among the others, the tightest margins remain those of the selected contingencies. The closest one outside the set is branch \mbox{71--72}, with a margin of $+83$~MVA at bus 72, the same as with branch \mbox{70--71} out. The pre-contingency plan (Case~7) is \$99M (14.5\%) cheaper but fails 3 of the 45 post-contingency scenarios (5 SSNs $\times$ 9 modelled contingencies). The failures are at bus 107 ($-79$~MVA, \mbox{105--107} out), bus 43 ($-43$~MVA, \mbox{34--43} out) and bus 53 ($-108$~MVA, \mbox{53--54} out). With at most four SSRs (Case~8), the problem is infeasible, even with all requirements relaxed by 2\%, which more than covers the projection error. An exact calculation without the projection confirms that at least five SSRs, one per SSN, are needed, because an SSN without its own unit falls short by 145--693~MVA even with 1,200~MVA at all 19 other candidates.

Three factors explain why every SSR sits at an SSN. First, attenuation: an SSR at an SSN adds almost its full contribution in every network state, whereas one at even the best neighbouring candidate, which is the one with the largest intact increase, adds much less and can add nothing under a contingency (Table~\ref{tab:loc118}, for a 600~MVA SSR). For example, a 600~MVA unit at bus 20 raises the fault level at SSN 21 by 219~MVA with all lines in service, but by nothing with branch \mbox{20--21} out, because that contingency removes the only short path between them. Second, distance: the SSNs are at least four branches apart, so one unit cannot support two SSNs (Case~8). Third, the contingency set: the critical contingency of each SSN separates it from most of its neighbourhood, so only a unit at the SSN itself is unaffected. With the SSN sites excluded (Case~9), as if a substation had no space, no combination of up to seven 1,200~MVA units at the other 15 candidates meets the post-contingency requirements. This result agrees with practice in South Australia, where synchronous condensers are connected at or very close to the nodes they support \cite{badrzadeh2020}. It depends on the inputs, however, since SSNs closer together, less severe contingencies or larger units at cheaper remote sites could make shared or remote units economic, in which case the method would select them.

\begin{table}[!t]
\caption{SSN Fault Level Increase, IEEE 118-Bus (MVA)}
\label{tab:loc118}
\centering
\footnotesize
\begin{tabular*}{\columnwidth}{@{\extracolsep{\fill}}rrrrrr@{}}
\toprule
 & \multicolumn{2}{r}{SSR at the SSN} & \multicolumn{3}{r}{SSR at best neighbouring candidate} \\
\cmidrule(lr){2-3}\cmidrule(l){4-6}
SSN & Intact & Worst \mbox{N-1} & Bus & Intact & Worst \mbox{N-1} (contingency) \\
\midrule
107 & 594 & 594 & 105 & 102 & 30 (105--107) \\
43 & 595 & 595 & 34 & 39 & 0 (34--43) \\
21 & 597 & 597 & 20 & 219 & 0 (20--21) \\
72 & 595 & 595 & 71 & 67 & 67 (--) \\
53 & 595 & 595 & 54 & 73 & 5 (53--54) \\
\bottomrule
\end{tabular*}
\end{table}

Because the $R/X$ ratios vary more widely in this system, adding the SSRs moves the fault current angle by up to $9.7^\circ$, compared with $0.5^\circ$ in the PJM system. Cases~6 and~7 were therefore re-solved once with $\varphi_s$ reset to the exact angles of the first solution. The plans did not change, the exact fault levels match the MILP to within $10^{-10}$~MVA, and each \mbox{N-1} solve takes about 126~s.

\section{Conclusions}\label{sec:concl}

This paper has presented an MILP method for the least-cost location and sizing of system strength resources that meet minimum three-phase fault level requirements under \mbox{N-1}. The network equations of every fault and contingency scenario are exact linear constraints, which avoids the matrix inverse that makes fault level constraints non-linear. The only approximation, a projection of the complex fault current onto its expected angle, is conservative and can be refined from the solution. The case studies lead to the following findings.
\begin{itemize}
\item In both systems, the least-cost plan for system-normal conditions fails \mbox{N-1}. Its worst margin is $-7.5$\% (PJM) and $-11.3$\% (IEEE 118-bus). Meeting \mbox{N-1} changed where the capacity was placed in the PJM system, at 5\% higher cost, whereas in the 118-bus system it added 900~MVA of capacity at 17\% higher cost.
\item Crediting fault current that does not meet operational requirements, such as those for protection, leads to inadequate plans. Treating grid-following IBRs as fault current sources halved the SSR capacity built in the PJM system and produced a plan that failed every scenario.
\item In both systems, the least-cost \mbox{N-1} plan has an SSR at each SSN. In the 118-bus system, where the SSNs are electrically remote from each other, no plan of up to seven SSRs met the \mbox{N-1} requirements with the SSN sites excluded.
\item The plans are provably optimal, as enumeration confirms for the PJM system. The 118-bus problem, with 50 scenarios and 80 binary variables, takes about two minutes (126~s) per solve on a desktop computer.
\end{itemize}

The case studies are synthetic, and all cost parameters and candidate ratings are illustrative values used only to test the MILP formulation on standard test systems. Neither the inputs nor the findings are intended to represent real utility cost estimates, actual power systems or live regulatory assessments.

The method has limitations that suggest future work. The candidates are synchronous condensers, consistent with the current position in the NEM \cite{aemo_tpss}. Once grid-forming batteries are accepted for the minimum level, they can be added as current-source candidates \cite{iec60909} with an earliest-availability year, which keeps the problem linear. Conversions of retiring units to synchronous condenser mode are another possible candidate type \cite{aemo_tpss}. The efficient level requires the available fault level at all IBR connection nodes, potentially with EMT studies \cite{aemo_ssrm}, and would need a different formulation. Shortlisted plans should also be confirmed with detailed short-circuit and EMT studies. The IEC 60909 simplifications (no load and equal EMFs) and the neglected transformer taps could be replaced by a load-flow-initialised calculation, and SSR sizes should state the reactance on which they are based. For large networks, Kron reduction to the SSN, candidate and source buses, which is exact for these fault calculations, and the screening of non-binding contingencies would keep the problem tractable. A multi-year, multi-scenario version linked to integrated system planning is the natural extension.

\end{document}